\documentclass[11pt,a4paper]{article}

\usepackage[T1]{fontenc}
\usepackage[utf8]{inputenc}
\usepackage{lmodern}
\usepackage[a4paper,margin=27mm]{geometry}
\usepackage{amsmath,amssymb,amsfonts,amsthm,mathtools}
\usepackage{bm}
\usepackage{mathrsfs}
\usepackage{microtype}
\usepackage{enumitem}
\usepackage[numbers,sort&compress]{natbib}
\usepackage{fancyhdr}
\usepackage[hidelinks]{hyperref}
\usepackage[nameinlink,capitalise]{cleveref}

\allowdisplaybreaks
\hypersetup{
  pdftitle={Non-uniform dependence for nondiffusive Oldroyd-B systems in critical Besov spaces},
  pdfauthor={Maotuo Guo and Ting Wang}
}

\newtheorem{theorem}{Theorem}[section]
\newtheorem{proposition}[theorem]{Proposition}
\newtheorem{lemma}[theorem]{Lemma}

\theoremstyle{remark}

\theoremstyle{definition}

\numberwithin{equation}{section}

\crefname{theorem}{Theorem}{Theorems}
\Crefname{theorem}{Theorem}{Theorems}
\crefname{lemma}{Lemma}{Lemmas}
\Crefname{lemma}{Lemma}{Lemmas}
\crefname{proposition}{Proposition}{Propositions}
\Crefname{proposition}{Proposition}{Propositions}
\crefname{remark}{Remark}{Remarks}
\Crefname{remark}{Remark}{Remarks}

\newcommand{\R}{\mathbb R}

\newcommand{\Z}{\mathbb Z}

\newcommand{\cS}{\mathcal S}

\newcommand{\cF}{\mathcal F}

\newcommand{\Div}{\operatorname{div}}
\newcommand{\supp}{\operatorname{supp}}
\newcommand{\Id}{\operatorname{Id}}
\newcommand{\PP}{\mathbb P}
\newcommand{\dd}{\,\mathrm d}

\newcommand{\norm}[2]{\left\lVert#1\right\rVert_{#2}}

\title{Non-uniform dependence for nondiffusive Oldroyd--B systems
in critical Besov spaces}
\author{Maotuo Guo\thanks{Corresponding author. Email: \href{mailto:guomaotuo@hrbust.edu.cn}{guomaotuo@hrbust.edu.cn}.},\quad
Ting Wang\thanks{Email: \href{mailto:2620800051@stu.hrbust.edu.cn}{2620800051@stu.hrbust.edu.cn}.}\\[4pt]
\small Department of Mathematics, Harbin University of Science and Technology\\
\small Harbin, China}
\date{}

\begin{document}
\maketitle
\thispagestyle{plain}

\begin{abstract}
Let $d\ge2$ and $1\le p<\infty$.  We prove that the classical
data-to-solution map for the incompressible Oldroyd--B system with viscous
velocity and no stress diffusion fails to be uniformly continuous on a
bounded family of smooth initial data in the critical Besov phase space
\[
 X_p=\dot B^{d/p-1}_{p,1}\times\dot B^{d/p}_{p,1}.
\]
If $1\le p<2d$, a high--low frequency expansion yields separation at every
sufficiently small fixed positive time.  If $2d\le p<\infty$, a
wavelength-scale Lagrangian phase shift yields separation along a sequence
of times tending to zero and bypasses the unavailable lower-order Eulerian
product estimate for $2d\le p$.
\end{abstract}



\section{Introduction}\label{sec:introduction}

We study the Cauchy problem for the incompressible Oldroyd--B system without
stress diffusion on $\R^d$, $d\ge2$,
\begin{equation}\label{eq:general-model}
\left\{
\begin{aligned}
&\partial_t u+u\cdot\nabla u-\nu\Delta u+\nabla p
   =\mu_1\Div \tau,
   &&t>0,\ x\in\R^d,\\
&\partial_t\tau+u\cdot\nabla\tau+\alpha\tau+Q_b(u,\tau)
   =\mu_2D(u),
   &&t>0,\ x\in\R^d,\\
&\Div u=0,\\
&(u,\tau)|_{t=0}=(u_0,\tau_0).
\end{aligned}
\right.
\end{equation}
Here $u=u(t,x)$ is the velocity, $p=p(t,x)$ is the pressure, and
$\tau=(\tau_{ij})_{1\le i,j\le d}$ is the elastic stress tensor.  The
parameters satisfy
\[
 \nu>0,\qquad \mu_1,\mu_2,\alpha\ge0,
 \qquad b\in[-1,1],
\]
and
\[
 D(u)=\frac{\nabla u+(\nabla u)^T}{2},
 \qquad
 \Omega(u)=\frac{\nabla u-(\nabla u)^T}{2},
\]
\[
 Q_b(u,\tau)=\tau\Omega(u)-\Omega(u)\tau
 +b\bigl(D(u)\tau+\tau D(u)\bigr).
\]
Oldroyd--B systems originate in the macroscopic theory of dilute polymeric
fluids \cite{Oldroyd,BirdArmstrongHassager} and remain a standard continuum
model for viscoelastic effects in complex fluids.  In the absence
of stress diffusion, we study non-uniform dependence on initial data for
system \eqref{eq:general-model}.

The study of well-posedness for system \eqref{eq:general-model} has a long
history; see
\cite{FernandezCaraGuillenOrtega,GuillopeSaut,LeiLiuZhou,LinLiuZhang,LionsMasmoudi,Renardy1991}.
For nondiffusive Besov theories, Chemin and Masmoudi \cite{CheminMasmoudi}
established local existence in the critical homogeneous Besov spaces
$\dot B^{d/p-1}_{p,1}\times\dot B^{d/p}_{p,1}$ for $1\le p<\infty$,
and global existence for sufficiently small initial data and coupling.
They also obtained a non-breakdown criterion in two dimensions.
Chen and Miao \cite{ChenMiao} obtained
unique small-data global solutions in $B^\sigma_{2,\infty}$ for $\sigma>d/2$;
and Fang and Zi \cite{FangZi} proved unique global solvability at
scaling-critical regularity in
$\dot B^{d/2-1}_{2,1}\times\dot B^{d/2}_{2,1}$ for anisotropic data that may
have a large vertical velocity component.  Global regularity and decay results
with positive stress diffusion
\cite{ConstantinKliegl,WangWuXuZhong,HuangLiuZi} exploit high-frequency stress
smoothing, which is absent from \eqref{eq:general-model}.

The natural critical phase space for \eqref{eq:general-model} is
\[
 X_p:=\dot B^{s-1}_{p,1}(\R^d)^d
      \times\dot B^s_{p,1}(\R^d)^{d\times d},
 \qquad s=\frac dp.
\]
For the source-free, undamped corotational specialization
$\mu_1=1$ and $\mu_2=\alpha=b=0$, De Anna and Paicu
\cite{DeAnnaPaicu} proved local existence and uniqueness in this
critical framework for $d\ge3$ and $1\le p<2d$.  At $p=2d$ the usual
lower-order product
$\dot B^{s-1}_{p,1}\cdot\dot B^s_{p,1}\to\dot B^{s-1}_{p,1}$ reaches its
endpoint, and it is unavailable as a general estimate for $p\ge2d$.
For the complementary range $2d\le p<\infty$, Guo
\cite{GuoPiola} established local Hadamard well-posedness for the
general nondiffusive Oldroyd--B family in \eqref{eq:general-model} in the same
critical phase space, for symmetric initial stresses.  In particular, the
data-to-solution map is continuous from $X_p$ into the corresponding solution
class on every common compact lifespan interval.  For the normalized
nondiffusive Oldroyd--B model
\[
 \nu=\mu_1=1,\qquad \mu_2=\alpha=b=0,
\]
Li, Yu and Zhu \cite{LiYuZhu} proved norm inflation in the product space
$\dot B^{d/p-1}_{p,r}\times\dot B^{d/p}_{p,r}$ when $d\ge2$, $1\le p\le\infty$ and
$1<r\le\infty$, thereby establishing ill-posedness of the model.
In the contrasting regime of inviscid velocity and fractional stress
dissipation of order $1/2\le\beta\le1$, Misio{\l}ek, Wu and Yu
\cite{MisiWuyu2026} established uniform-in-time Lipschitz continuity of
the solution map in suitable Sobolev topologies for small data in
dimensions $d=2,3$.

There has been considerable research on non-uniform continuity of solution
maps.  For incompressible Euler, Himonas and Misio{\l}ek
\cite{HimonasMisiolek} proved, in dimensions $d=2,3$, non-uniform continuity
in $H^\sigma(\mathbb T^d)$ for every $\sigma\in\mathbb R$ and in
$H^\sigma(\R^d)$ for every $\sigma>0$.  On $\R^d$, $d\ge2$, Inci
\cite{InciEuler} showed that, for
$\sigma>1+d/2$ and every $T>0$, the solution map in $H^\sigma$ is
nowhere locally uniformly continuous and
nowhere differentiable.  Using localized Galilean boosts, Bourgain and Li
\cite{BourgainLiEuler} proved non-uniform continuity of the trajectory map
from $H^\sigma(\R^d)$ into $C([0,T];H^\sigma(\R^d))$ for $d\ge2$,
$\sigma\ge0$, and every $T>0$, including the $L^2$ endpoint.
In Besov spaces, Pastrana
\cite{Pastrana} proved, for $d=2,3$, that the trajectory map
is not uniformly continuous on the unit ball of
$B^\sigma_{p,r}(\mathbb T^d)$ when $\sigma\in\mathbb R$ and
$1\le p,r\le\infty$, or on the unit ball of $B^\sigma_{2,r}(\R^d)$ when
$\sigma>1+d/2$ and $2\le r\le\infty$.  Li, Yu and Zhu
\cite{LiYuZhuEuler} considered the nonhomogeneous Besov spaces
$B^\sigma_{p,r}(\R^d)$, $d\ge2$, and proved non-uniform continuity of the
Euler solution map.  Further related studies for other
equations can be found in
\cite{HolmesKeyfitzTiglay,InciBoussinesq,LiYinZhuMHD,LiYuZhuShallowWater,ZhangBoussinesq}.

Throughout the paper, $\dot B^s_{p,r}=\dot B^s_{p,r}(\R^d)$, and vector and
tensor norms are understood componentwise.  With $s=d/p$, set
\[
 \begin{aligned}
 Y_T^p=\{(u,\tau):\;&u\in C([0,T];\dot B^{s-1}_{p,1})
             \cap L^1(0,T;\dot B^{s+1}_{p,1}),\\
 &\Div u=0,\quad \tau\in C([0,T];\dot B^s_{p,1})\}.
 \end{aligned}
\]
The initial stress is assumed symmetric; this symmetry is preserved by
\eqref{eq:general-model}.

\begin{theorem}\label{thm:main}
Let $d\ge2$, $1\le p<\infty$, and $s=d/p$.  For system
\eqref{eq:general-model}, there exist $T_0>0$ and two sequences of smooth
initial data $U_{0,n}^{(1)},U_{0,n}^{(2)}\in X_p$, uniformly bounded in $X_p$,
with divergence-free velocities and symmetric stresses, such that the
corresponding unique classical solutions
$U_n^{(1)},U_n^{(2)}\in Y_{T_0}^p$ satisfy
\[
 \norm{U_{0,n}^{(1)}-U_{0,n}^{(2)}}{X_p}\longrightarrow0,
\]
but
\begin{equation}\label{eq:trajectory-separation-main}
 \liminf_{n\to\infty}
 \sup_{0\le t\le T_0}
 \norm{U_n^{(1)}(t)-U_n^{(2)}(t)}{X_p}>0.
\end{equation}
Consequently, the classical data-to-solution map on this bounded family of
initial data is not uniformly continuous as a map into $C([0,T_0];X_p)$.

More precisely, the following stronger range-dependent statements hold.
\begin{enumerate}[label=\textnormal{(\roman*)}]
\item If $1\le p<2d$, then for every sufficiently small fixed
$0<t\le T_0$ the data may be chosen so that
\[
 \liminf_{n\to\infty}
 \norm{U_n^{(1)}(t)-U_n^{(2)}(t)}{X_p}
 \ge c_p t-C_p t^2>0.
\]
Thus the time-$t$ solution map itself is not uniformly continuous.
\item If $p\ge2d$, then the data may be chosen together with times
$t_n\downarrow0$ such that
\[
 \liminf_{n\to\infty}
 \norm{U_n^{(1)}(t_n)-U_n^{(2)}(t_n)}{X_p}
 \ge c_p>0.
\]
\end{enumerate}
\end{theorem}

\paragraph{Proof overview.}
For $1\le p<2d$, a low-frequency velocity of size $2^{-n}$ transports a stress
packet concentrated at frequency $2^n$.  The first variation
$-t\,g_n\cdot\nabla\tau_n$ has order-one critical norm, while an Eulerian error
system bounds the relevant dyadic block of the stress remainder by $Ct^2$ in
the critical scaling.  This yields separation at every sufficiently small
fixed positive time.

For $2d\le p<\infty$, the corresponding Eulerian expansion would require an
unavailable product estimate.  We instead choose $t_n\downarrow0$ and a
low-frequency velocity so that the associated Lagrangian flow displaces the
stress packet on its wavelength scale.  The resulting finite phase shift gives
a frequency-localized lower bound, while all remaining displacement terms are
$o(2^{-n})$.  This yields separation along the times $t_n$.

The rest of the paper is organized as follows.  \Cref{sec:preliminaries}
collects the required tools, including a uniform lifespan estimate for smooth data.
\Cref{sec:low-p-proof,sec:high-p-proof} treat the low- and high-$p$ ranges,
respectively.

\section{Preliminaries}\label{sec:preliminaries}

For the following discussion of the homogeneous Littlewood--Paley decomposition
and Besov spaces, we refer to Bahouri, Chemin and Danchin
\cite{BahouriCheminDanchin}.  Fix a nonnegative radial
cutoff $\varphi\in C_c^\infty(\R^d)$ supported in an annulus and satisfying
\[
 \sum_{j\in\Z}\varphi(2^{-j}\xi)=1\quad(\xi\ne0).
\]
Write
\[
 \dot\Delta_j f=\cF^{-1}(\varphi(2^{-j}\xi)\widehat f(\xi)),
 \qquad
 \dot S_j f=\sum_{k<j}\dot\Delta_k f.
\]
For $s\in\R$ and $1\le p,r\le\infty$, the homogeneous Besov norm is
\[
 \norm{f}{\dot B^s_{p,r}}=
 \left\|\left(2^{js}\norm{\dot\Delta_j f}{L^p}\right)_{j\in\Z}\right\|_{\ell^r},
\]
The homogeneous spaces are realized in $\mathcal S'_h$, where
$\lim_{j\to-\infty}\|\dot S_j f\|_{L^\infty}=0$.  This excludes polynomial
components.

The following standard product estimates are recalled from
\cite{BahouriCheminDanchin}.
\begin{lemma}\label{lem:product}
Set $s=d/p$.
\begin{enumerate}[label=\textnormal{(\roman*)}]
\item For every $1\le p<\infty$, $\dot B^s_{p,1}\hookrightarrow L^\infty$
and $\dot B^s_{p,1}$ is an algebra, with
\begin{equation}\label{eq:product1}
 \norm{fg}{\dot B^s_{p,1}}\lesssim
 \norm{f}{\dot B^s_{p,1}}\norm{g}{\dot B^s_{p,1}}.
\end{equation}
For $\Div v=0$, the identity $v\cdot\nabla f=\Div(vf)$ and
\eqref{eq:product1} give
\begin{equation}\label{eq:product-div-crit}
 \norm{v\cdot\nabla f}{\dot B^{s-1}_{p,1}}
 \lesssim \norm{v}{\dot B^s_{p,1}}\norm{f}{\dot B^s_{p,1}}.
\end{equation}

\item For $1\le p<2d$, the lower-order product estimate is
\begin{equation}\label{eq:product2}
 \norm{fg}{\dot B^{s-1}_{p,1}}\lesssim
 \norm{f}{\dot B^{s-1}_{p,1}}\norm{g}{\dot B^s_{p,1}}.
\end{equation}
For $\Div v=0$, applying the same identity with \eqref{eq:product2} gives
\begin{equation}\label{eq:product-div-low}
 \norm{v\cdot\nabla f}{\dot B^{s-2}_{p,1}}
 \lesssim \norm{v}{\dot B^{s-1}_{p,1}}\norm{f}{\dot B^s_{p,1}}.
\end{equation}
By interpolation and Young's inequality, \eqref{eq:product-div-low}
also gives, for $\Div h=0$ and every $\varepsilon>0$,
\begin{equation}\label{eq:besov-interpolation-absorb}
 \norm{h\cdot\nabla v}{\dot B^{s-2}_{p,1}}
 \le \varepsilon\norm{h}{\dot B^s_{p,1}}
 +C_\varepsilon\norm{h}{\dot B^{s-2}_{p,1}}\norm{v}{\dot B^s_{p,1}}^2.
\end{equation}
\end{enumerate}
\end{lemma}

% Homogeneous specialization of Danchin's estimates with p_2=p and r=1.
% The critical ell^1 velocity norm also covers the upper endpoint.
We shall use the following transport and commutator estimates; see
\cite{DanchinTransport}.
\begin{lemma}\label{lem:commutator}\label{lem:transport}
Let $1\le p<\infty$, $s=d/p$, and let $p'$ be the conjugate exponent of $p$.
Suppose that $\Div v=0$ and
\[
 -1-d\min\left\{\frac1p,\frac1{p'}\right\}<\sigma\le1+s.
\]
Then
\[
 \sum_{j\in\Z}2^{j\sigma}\norm{[v\cdot\nabla,\dot\Delta_j]f}{L^p}
 \lesssim \norm{\nabla v}{\dot B^s_{p,1}}\norm{f}{\dot B^\sigma_{p,1}}.
\]
Moreover, let $T>0$ and assume that
$\nabla v\in L^1(0,T;\dot B^s_{p,1})$.  Let $f$ solve
\[
 \partial_t f+v\cdot\nabla f=F,
 \qquad f|_{t=0}=f_0.
\]
If $f_0\in\dot B^\sigma_{p,1}$ and
$F\in L^1(0,T;\dot B^\sigma_{p,1})$, then, for $0\le t\le T$,
\[
\begin{aligned}
 \norm{f(t)}{\dot B^\sigma_{p,1}}
 &\le
 \exp\left(C\int_0^t\norm{\nabla v(r)}{\dot B^s_{p,1}}\dd r\right)\\
 &\quad\times
 \left(\norm{f_0}{\dot B^\sigma_{p,1}}+
 \int_0^t\norm{F(r)}{\dot B^\sigma_{p,1}}\dd r\right).
\end{aligned}
\]
\end{lemma}

We shall also use the following heat estimate; see
\cite{BahouriCheminDanchin}.
\begin{lemma}\label{lem:heat}
Let $\sigma\in\R$ and let $u$ solve
\[
 \partial_t u-\Delta u=F,
 \qquad u|_{t=0}=u_0.
\]
Then, for all $T>0$,
\[
 \norm{u}{L^\infty(0,T;\dot B^\sigma_{p,1})}
 +\norm{u}{L^1(0,T;\dot B^{\sigma+2}_{p,1})}
 \lesssim
 \norm{u_0}{\dot B^\sigma_{p,1}}+
 \norm{F}{L^1(0,T;\dot B^\sigma_{p,1})}.
\]
\end{lemma}

Related oscillatory estimates are used in \cite{LiYuZhuEuler,Pastrana}.
We record the form needed here.

\begin{lemma}\label{lem:localized}
Let $\lambda_n\sim2^n$ and $\theta\in\{\sin,\cos\}$.  If $a\in\mathcal S$ has Fourier support in a sufficiently small ball around the origin, then
\[
 \norm{A_n a(x)\theta(\lambda_n x_k)}{\dot B^\sigma_{p,r}}
 \sim |A_n|2^{n\sigma}\norm{a}{L^p},
 \qquad \sigma\in\R,
 \quad 1\le p,r\le\infty.
\]
For every nonzero $a\in\mathcal S$, whether or not it is frequency localized,
\[
 \liminf_{n\to\infty}\norm{a(x)\theta(\lambda_n x_k)}{L^p}>0,
 \qquad 1\le p\le\infty.
\]
Moreover, choose the dyadic partition so that
$c_\varphi:=\frac12\varphi(\kappa e_1)>0$, where $\kappa=17/12$.
Then every nonzero $A\in\mathcal S$ satisfies
\[
 \liminf_{n\to\infty}
 \norm{\dot\Delta_n\big(A(x)\theta(\kappa2^n x_k)\big)}{L^p}>0,
 \qquad 1\le p\le\infty.
\]
The positive lower bound may depend on $A,p,\theta$ and the fixed partition,
but it is independent of $n$.
\end{lemma}

\begin{proof}
For a frequency-localized $a$, modulation places the Fourier support of
$a\theta(\lambda_nx_k)$ in an annulus of size $2^n$.  Only finitely many
blocks with $|j-n|\le C$ contribute, so their $L^p$ boundedness and finite
block reconstruction give
\[
 \norm{a\theta(\lambda_nx_k)}{\dot B^\sigma_{p,r}}
 \sim 2^{n\sigma}\norm{a\theta(\lambda_nx_k)}{L^p}.
\]
For every nonzero $a\in\mathcal S$ and $1\le p<\infty$, periodic averaging
gives
\[
\begin{aligned}
 \int_{\R^d}|a(x)|^p|\theta(\lambda_nx_k)|^p\,dx
 &\longrightarrow m_p\int_{\R^d}|a(x)|^p\,dx,\\
 m_p&=\frac1{2\pi}\int_0^{2\pi}|\theta(y)|^p\,dy>0,
\end{aligned}
\]
For $p=\infty$, take an open ball on which
$|a|\ge\|a\|_{L^\infty}/2$ and use the oscillation of $\theta$.
Together with the trivial
upper bound, this proves the first two assertions.

Finally, let $K=\mathcal F^{-1}\varphi$.  The convolution formula and
$\|A(\cdot-h)-A\|_{L^p}\le |h|\|\nabla A\|_{L^p}$ yield
\[
\begin{aligned}
 &\norm{e^{-i\kappa2^nx_k}\dot\Delta_n(Ae^{i\kappa2^nx_k})
       -\varphi(\kappa e_k)A}{L^p}\\
 &\qquad\le 2^{-n}\norm{\nabla A}{L^p}
       \int_{\R^d}|y|\,|K(y)|\,\dd y\longrightarrow0,
 \qquad 1\le p\le\infty.
\end{aligned}
\]
The same estimate holds for the negative carrier.  Expressing $\theta$
as a combination of the two carriers and using
$\varphi(\pm\kappa e_k)=2c_\varphi>0$, the preceding $L^p$ lower bound
applied to $A$ proves the last assertion.
\end{proof}

We also need the following proposition, which gives a common interval of
classical existence for the solution sequences used in the separation
arguments below and follows from a straightforward adaptation of the
arguments of De Anna and Paicu \cite{DeAnnaPaicu} and
Guo \cite{GuoPiola}.

\begin{proposition}
\label{prop:uniform-lifespan}
Let $d\ge2$, $1\le p<\infty$, $s=d/p$, and fix the parameters in
\eqref{eq:general-model}.  For every $M\ge1$, there exist
$\varepsilon_*>0$, $T_*>0$, and $C_*>0$ such that, whenever
$u_0\in\mathcal S(\R^d)^d$ and
$\tau_0\in\mathcal S(\R^d)^{d\times d}$ are real-valued,
$\Div u_0=0$, $\tau_0$ is symmetric, and
\[
 \norm{u_0}{\dot B^{s-1}_{p,1}}\le\varepsilon_*,
 \qquad
 \norm{\tau_0}{\dot B^s_{p,1}}\le M,
\]
the corresponding classical solution exists on $[0,T_*]$, belongs to $Y_{T_*}^p$,
and satisfies, for $0\le t\le T_*$,
\begin{align}
 \norm{u}{L^\infty(0,t;\dot B^{s-1}_{p,1})}
 +\norm{u}{L^1(0,t;\dot B^{s+1}_{p,1})}
 &\le C_*\bigl(\norm{u_0}{\dot B^{s-1}_{p,1}}+t\bigr),
 \label{eq:uniform-u}\\
 \norm{\tau}{L^\infty(0,t;\dot B^s_{p,1})}
 &\le C_*.
 \label{eq:uniform-stress}
\end{align}
\end{proposition}

\section{Proof in the case \texorpdfstring{$1\le p<2d$}{1 <= p < 2d}}\label{sec:low-p-proof}

Choose $\varepsilon>0$ so small that all support inclusions below lie in the
region where $\varphi(2^{-n}\cdot)$ is bounded from below.  Let
$\rho\in C_c^\infty((-1,1))$ be nonnegative, even and nonzero, and define
$\phi\in\cS(\R)$ by
\[
 \widehat\phi(\xi)=\rho(\xi/\varepsilon).
\]
Then $\phi$ is real-valued and even, and
$\supp\widehat\phi\subset[-\varepsilon,\varepsilon]$.
Multiplying $\rho$ by a sufficiently small positive constant, we also
arrange
\[
 \|\phi\|_{L^\infty}^{d-1}\|\phi'\|_{L^\infty}<1.
\]
Set
\[
 \Phi(x_3,\ldots,x_d)=
 \begin{cases}
 \phi(x_3)\cdots\phi(x_d),& d\ge3,\\
 1,&d=2.
 \end{cases}
\]
For $n\gg1$, define the high-frequency scalar function
\begin{equation}\label{eq:fn-definition}
 f_n(x)=2^{-n(s+2)}\phi(x_1)
 \cos\left(\frac{17}{12}2^n x_1\right)
 \phi(x_2)\Phi(x_3,\ldots,x_d).
\end{equation}
Define the symmetric matrix $\tau_n$ by
\begin{equation}\label{eq:taun-definition}
 \tau_n=
 \begin{pmatrix}
 \partial_{22}f_n&-\partial_{12}f_n&0&\cdots&0\\
 -\partial_{21}f_n&\partial_{11}f_n&0&\cdots&0\\
 0&0&0&\cdots&0\\
 \vdots&\vdots&\vdots&\ddots&\vdots\\
 0&0&0&\cdots&0
 \end{pmatrix}.
\end{equation}
Then
\begin{equation}\label{eq:taun-divzero}
 \Div\tau_n=0.
\end{equation}
Since the Fourier support of $\tau_n$ is contained in a fixed annulus of size $2^n$, \Cref{lem:localized} gives, for any $\sigma\in\R$ and $1\le r\le\infty$,
\begin{equation}\label{eq:taun-size}
 \norm{\tau_n}{\dot B^\sigma_{p,r}}
 \lesssim 2^{n(\sigma-s)}.
\end{equation}

We also define the low-frequency divergence-free vector field
\begin{equation}\label{eq:gn-definition}
 g_n(x)=\frac{12}{17}2^{-n}\Phi(x_3,\ldots,x_d)
 \begin{pmatrix}
 -\phi(x_1)\phi'(x_2)\\
 \phi'(x_1)\phi(x_2)\\
 0\\
 \vdots\\
 0
 \end{pmatrix}.
\end{equation}
Then
\begin{equation}\label{eq:gn-size}
 \Div g_n=0,
 \qquad
 \norm{g_n}{\dot B^{s-1}_{p,1}}\lesssim2^{-n}.
\end{equation}

\begin{lemma}\label{lem:besov-key-lower}
There exists a constant $c_*>0$, independent of $n$, such that
\begin{equation}\label{eq:besov-key-lower}
 \liminf_{n\to\infty}2^{ns}\norm{\dot\Delta_n(g_n\cdot\nabla\tau_n)}{L^p}
 \ge c_*.
\end{equation}
Consequently,
\[
 \liminf_{n\to\infty}\norm{g_n\cdot\nabla\tau_n}{\dot B^s_{p,\infty}}
 \ge c_*.
\]
\end{lemma}

\begin{proof}
Put $\lambda_n=(17/12)2^n$.  Since
$\supp\widehat\phi\subset[-\varepsilon,\varepsilon]$, there is a dimensional
constant $C_d$ such that
\[
 \supp\widehat{g_n}\subset B(0,C_d\varepsilon).
\]
By \eqref{eq:fn-definition} and \eqref{eq:taun-definition},
\[
 \supp\widehat{\tau_n}
 \subset
 \big(\lambda_ne_1+B(0,C_d\varepsilon)\big)
 \cup
 \big(-\lambda_ne_1+B(0,C_d\varepsilon)\big).
\]
Consequently,
\[
 \supp\mathcal F(g_n\cdot\nabla\tau_n)
 \subset
 \big(\lambda_ne_1+B(0,2C_d\varepsilon)\big)
 \cup
 \big(-\lambda_ne_1+B(0,2C_d\varepsilon)\big).
\]
Thus, by the choice of $\varepsilon$, the relevant high-frequency support lies
where $\varphi(2^{-n}\cdot)\ge c_\varphi$.  Since the oscillation of $f_n$ is
in the $x_1$ direction, the
principal component of $\tau_n$ is
\[
 (\tau_n)_{22}=\partial_{11}f_n
 =-\left(\frac{17}{12}\right)^2 2^{-ns}
 \phi(x_1)\phi(x_2)\Phi(x_3,\ldots,x_d)
 \cos\left(\frac{17}{12}2^n x_1\right)+R_n,
\]
where
\[
 \norm{R_n}{L^p}\lesssim2^{-n(s+1)},
 \qquad
 \norm{\partial_1R_n}{L^p}\lesssim2^{-ns}.
\]
Taking the $x_1$ derivative of this principal term and multiplying by the first component of $g_n$ gives
\begin{align*}
 g_n\cdot\nabla(\tau_n)_{22}
 &=C_0 2^{-ns}\Phi^2(x_3,\ldots,x_d)
 \phi^2(x_1)\phi(x_2)\phi'(x_2)
 \sin\left(\frac{17}{12}2^n x_1\right)+E_n,
\end{align*}
where $C_0\ne0$.  Here $E_n$ collects the contribution of $g_n\cdot\nabla R_n$ and the lower-order terms in which derivatives fall on the cutoffs; the preceding bounds imply
\[
 2^{ns}\norm{E_n}{L^p}\lesssim2^{-n}.
\]
Therefore, by the oscillatory lower bound in \Cref{lem:localized},
\[
 \liminf_{n\to\infty}2^{ns}\norm{\dot\Delta_n\big(g_n\cdot\nabla(\tau_n)_{22}\big)}{L^p}
 \ge c_*>0.
\]
The matrix norm dominates the norm of this component, and \eqref{eq:besov-key-lower} follows.
\end{proof}

We now define two exact solutions.  First, by \eqref{eq:taun-divzero},
\begin{equation}\label{eq:first-besov-solution}
 (u^{1,n},\tau^{1,n})(t)=(0,e^{-\alpha t}\tau_n)
\end{equation}
is an exact solution of \eqref{eq:general-model} with initial data $(0,\tau_n)$.  Second, let $(u^{-1,n},\tau^{-1,n})$ be the solution of \eqref{eq:general-model} with initial data
\begin{equation}\label{eq:second-besov-solution-data}
 (u^{-1,n}_0,\tau^{-1,n}_0)=(g_n,\tau_n).
\end{equation}
By \eqref{eq:taun-size} and \eqref{eq:gn-size}, both families of data are uniformly bounded in $\dot B^{s-1}_{p,1}\times\dot B^s_{p,1}$, with divergence-free velocities and symmetric stresses, and their initial distance satisfies
\begin{equation}\label{eq:besov-initial-close}
 \norm{u^{1,n}_0-u^{-1,n}_0}{\dot B^{s-1}_{p,1}}+
 \norm{\tau^{1,n}_0-\tau^{-1,n}_0}{\dot B^s_{p,1}}
 =\norm{g_n}{\dot B^{s-1}_{p,1}}\to0.
\end{equation}

By \eqref{eq:gn-size},
$\|g_n\|_{\dot B^{s-1}_{p,1}}\to0$, and \eqref{eq:taun-size} gives
$\sup_n\|\tau_n\|_{\dot B^s_{p,1}}<\infty$.  Hence
\Cref{prop:uniform-lifespan} supplies a common classical existence interval
for all $n\ge n_0$, after increasing $n_0$ if necessary.  Set
\begin{equation}\label{eq:Pn-definition}
 P_n=-g_n\cdot\nabla\tau_n-Q_b(g_n,\tau_n)+\mu_2D(g_n).
\end{equation}

\begin{lemma}\label{lem:besov-expansion}
Assume $1\le p<2d$ and set $s=d/p$.  There exist $T\in(0,1]$ and
$C>0$, independent of $n\ge n_0$, such that for $0\le t\le T$,
\begin{align}\label{eq:velocity-bound-besov}
 \norm{u^{-1,n}}{L^\infty(0,t;\dot B^{s-1}_{p,1})}
 +\norm{u^{-1,n}}{L^1(0,t;\dot B^{s+1}_{p,1})}
 &\le C(2^{-n}+t),\\
\label{eq:stress-bound-besov}
 \norm{\tau^{-1,n}}{L^\infty(0,t;\dot B^s_{p,1})}
 &\le C,\\
\label{eq:besov-first-order-expansion}
 \norm{\tau^{-1,n}(t)-e^{-\alpha t}\tau_n-tP_n}{\dot B^{s-1}_{p,1}}
 &\le Ct^2 2^{-n}.
\end{align}
\end{lemma}

\begin{proof}
The first two estimates follow from \Cref{prop:uniform-lifespan}.

We prove the expansion.  Since $\Div\tau_n=0$, the first stress derivative at the initial time is
\[
 \partial_t\tau^{-1,n}\big|_{t=0}=-\alpha\tau_n+P_n,
 \qquad
 P_n=-g_n\cdot\nabla\tau_n-Q_b(g_n,\tau_n)+\mu_2D(g_n).
\]
Define the parabolic velocity corrector by
\begin{equation}\label{eq:besov-Un-corrector}
 U_n(t)=e^{\nu t\Delta}g_n-
 \int_0^t e^{\nu(t-\sigma)\Delta}\PP(g_n\cdot\nabla g_n)\,\dd\sigma.
\end{equation}
The explicit frequency localization of $g_n$ and $\tau_n$ gives
\begin{equation}\label{eq:besov-P-estimates}
 \begin{gathered}
 \norm{P_n}{\dot B^{s-1}_{p,1}}\lesssim2^{-n},
 \qquad
 \norm{P_n}{\dot B^s_{p,1}}\lesssim1,\\
 \norm{\PP(g_n\cdot\nabla g_n)}{\dot B^{s-1}_{p,1}}
 +\norm{\PP(g_n\cdot\nabla g_n)}{\dot B^s_{p,1}}\lesssim2^{-2n}.
 \end{gathered}
\end{equation}
Since $\widehat g_n$ is supported in a fixed ball, \eqref{eq:gn-size}
gives $\norm{g_n}{\dot B^\sigma_{p,1}}\lesssim2^{-n}$ for each fixed
$\sigma\ge s-1$.

For $r\in\{s-1,s\}$, the explicit formula for $U_n$ and the heat semigroup
give, with $\widetilde U_n=U_n-g_n$,
\[
 \begin{aligned}
 \|U_n(t)\|_{\dot B^r_{p,1}}&\le C2^{-n},\\
 \|\widetilde U_n(t)\|_{\dot B^r_{p,1}}
 &\le \nu t\|g_n\|_{\dot B^{r+2}_{p,1}}
       +t\|\PP(g_n\cdot\nabla g_n)\|_{\dot B^r_{p,1}}
 \le Ct2^{-n}.
 \end{aligned}
\]
Consequently,
\begin{align}
 \sup_{0\le r\le t}\|\widetilde U_n(r)\|_{\dot B^{s-1}_{p,1}}
 &\lesssim t2^{-n},\label{eq:besov-Utilde-low}\\
 \int_0^t\|\widetilde U_n(r)\|_{\dot B^s_{p,1}}\,\dd r
 &\lesssim t^2 2^{-n}.\label{eq:besov-Utilde-high}
\end{align}

Set
\begin{equation}\label{eq:besov-vzeta-def}
 v_n=u^{-1,n}-U_n,
 \qquad
 \zeta_n=\tau^{-1,n}-e^{-\alpha t}\tau_n-tP_n.
\end{equation}
Subtracting the equation solved by $U_n$ from the projected velocity equation gives
\begin{align}\label{eq:besov-vn-equation-new}
 \partial_t v_n-\nu\Delta v_n
&=-\PP\big(u^{-1,n}\cdot\nabla u^{-1,n}-U_n\cdot\nabla U_n\big)
 -\PP\big(U_n\cdot\nabla U_n-g_n\cdot\nabla g_n\big)
\notag\\
&\quad +\mu_1\PP\Div\zeta_n+t\mu_1\PP\Div P_n,
 \qquad v_n|_{t=0}=0.
\end{align}
For the stress error, writing
\[
 \tau_n^a(t)=e^{-\alpha t}\tau_n+tP_n,
 \qquad
 u^{-1,n}=g_n+\widetilde U_n+v_n,
\]
one obtains
\begin{equation}\label{eq:besov-zetan-equation-new}
\begin{aligned}
&\partial_t\zeta_n+u^{-1,n}\cdot\nabla\zeta_n
 +\alpha\zeta_n+Q_b(u^{-1,n},\zeta_n)-\mu_2D(v_n)\\
&\quad=\mu_2D(\widetilde U_n)-\alpha tP_n
 -\big(u^{-1,n}\cdot\nabla\tau_n^a-g_n\cdot\nabla\tau_n\big)\\
&\qquad
 -\big(Q_b(u^{-1,n},\tau_n^a)-Q_b(g_n,\tau_n)\big),\\
&\zeta_n|_{t=0}=0.
\end{aligned}
\end{equation}
Interpolation in \eqref{eq:velocity-bound-besov} gives
\[
 u^{-1,n}\in L^1(0,T;\dot B^s_{p,1}).
\]
By \eqref{eq:product-div-crit} and \eqref{eq:product2}, the transport,
stretching, and source terms in the stress equation belong to
$L^1(0,T;\dot B^{s-1}_{p,1})$.  Integrating the stress equation with
damping and using \eqref{eq:besov-P-estimates} gives
\[
 \zeta_n\in C([0,T];\dot B^{s-1}_{p,1}).
\]

Set
\[
 V_n(t)=\norm{v_n}{L^\infty(0,t;\dot B^{s-2}_{p,1})}
 +\norm{v_n}{L^1(0,t;\dot B^s_{p,1})},
 \qquad
 M_n(t)=\norm{\zeta_n}{L^\infty(0,t;\dot B^{s-1}_{p,1})}.
\]
Since $u^{-1,n}=U_n+v_n$, for every $\varepsilon>0$,
\begin{align}\label{eq:besov-absorb-velocity}
 \norm{u^{-1,n}\cdot\nabla u^{-1,n}-U_n\cdot\nabla U_n}{\dot B^{s-2}_{p,1}}
 &\le \varepsilon\norm{v_n}{\dot B^s_{p,1}}
\notag\\
&\quad+C_\varepsilon\norm{v_n}{\dot B^{s-2}_{p,1}}
 \big(\norm{u^{-1,n}}{\dot B^s_{p,1}}^2+\norm{U_n}{\dot B^s_{p,1}}^2\big).
\end{align}
Furthermore,
\[
 U_n\cdot\nabla U_n-g_n\cdot\nabla g_n
 =\widetilde U_n\cdot\nabla U_n+g_n\cdot\nabla\widetilde U_n.
\]
The divergence-form product estimate and the bounds on $g_n$, $U_n$,
and $\widetilde U_n$ imply
\begin{equation}\label{eq:besov-UU-residual}
 \int_0^t
 \norm{U_n\cdot\nabla U_n-g_n\cdot\nabla g_n}{\dot B^{s-2}_{p,1}}\,\dd r
 \lesssim t^2 2^{-2n},
\end{equation}
and \eqref{eq:besov-P-estimates} gives
\begin{equation}\label{eq:besov-velocity-explicit-residual}
 \int_0^t\sigma\norm{\Div P_n}{\dot B^{s-2}_{p,1}}\,\dd\sigma
 \lesssim t^2 2^{-n}.
\end{equation}
Applying the heat estimate to \eqref{eq:besov-vn-equation-new}, choosing $\varepsilon$ small and absorbing the $L^1_t\dot B^s_{p,1}$ term, yields
\begin{align}\label{eq:besov-V-estimate-new}
 V_n(t)
&\le C\int_0^t \norm{v_n(\sigma)}{\dot B^{s-2}_{p,1}}
 \big(\norm{u^{-1,n}(\sigma)}{\dot B^s_{p,1}}^2+\norm{U_n(\sigma)}{\dot B^s_{p,1}}^2\big)\,\dd\sigma
\notag\\
&\quad+C\int_0^t\norm{\zeta_n(\sigma)}{\dot B^{s-1}_{p,1}}\,\dd\sigma
 +C\big(t^2 2^{-n}\big).
\end{align}

We next estimate \eqref{eq:besov-zetan-equation-new}.  The terms containing $v_n$ are controlled by the smoothing norm:
\begin{align}\label{eq:besov-stress-vterms}
&\norm{v_n\cdot\nabla\tau_n^a}{\dot B^{s-1}_{p,1}}
 +\norm{Q_b(v_n,\tau_n^a)}{\dot B^{s-1}_{p,1}}
 +\norm{D(v_n)}{\dot B^{s-1}_{p,1}}
 \lesssim \norm{v_n}{\dot B^s_{p,1}}.
\end{align}
The corrector terms are small after time integration:
\begin{align}\label{eq:besov-stress-Utilde-terms}
&\int_0^t\Big(
 \norm{\widetilde U_n\cdot\nabla\tau_n^a}{\dot B^{s-1}_{p,1}}
 +\norm{Q_b(\widetilde U_n,\tau_n^a)}{\dot B^{s-1}_{p,1}}
 +\norm{D(\widetilde U_n)}{\dot B^{s-1}_{p,1}}
 \Big)\,\dd\sigma
\notag\\
&\qquad\lesssim t^2 2^{-n}.
\end{align}
Finally, using \eqref{eq:besov-P-estimates}, the low-frequency size of $g_n$, and $|e^{-\alpha\sigma}-1|\lesssim\sigma$, we have
\begin{equation}\label{eq:besov-stress-explicit-terms}
\begin{aligned}
&\int_0^t\Big(
 \norm{g_n\cdot\nabla((e^{-\alpha\sigma}-1)\tau_n+\sigma P_n)}
 {\dot B^{s-1}_{p,1}}\\
&\qquad
 +\norm{Q_b(g_n,(e^{-\alpha\sigma}-1)\tau_n+\sigma P_n)}
 {\dot B^{s-1}_{p,1}}
 +\sigma\norm{P_n}{\dot B^{s-1}_{p,1}}
 \Big)\,\dd\sigma\\
&\qquad\lesssim t^2 2^{-n}.
\end{aligned}
\end{equation}
The transport estimate for \eqref{eq:besov-zetan-equation-new}, together with \eqref{eq:besov-stress-vterms}--\eqref{eq:besov-stress-explicit-terms}, gives
\begin{align}\label{eq:besov-M-estimate-new}
 M_n(t)
&\le C V_n(t)
 +C\int_0^t M_n(\sigma)\norm{u^{-1,n}(\sigma)}{\dot B^{s+1}_{p,1}}\,\dd\sigma
 +C\big(t^2 2^{-n}\big).
\end{align}
Choose $\lambda>0$ small enough and put $E_n(t)=V_n(t)+\lambda M_n(t)$.  Combining \eqref{eq:besov-V-estimate-new} and \eqref{eq:besov-M-estimate-new}, we obtain
\[
 E_n(t)\le C\int_0^t E_n(\sigma)\,\beta_n(\sigma)\,\dd\sigma
 +C\big(t^2 2^{-n}\big),
\]
where
\[
 \beta_n=1+\norm{u^{-1,n}}{\dot B^s_{p,1}}^2
 +\norm{U_n}{\dot B^s_{p,1}}^2
 +\norm{u^{-1,n}}{\dot B^{s+1}_{p,1}}.
\]
The family $\beta_n$ is uniformly bounded in $L^1(0,T)$: this follows from \eqref{eq:velocity-bound-besov} and the heat estimate for $U_n$ in \eqref{eq:besov-Un-corrector}.  Gronwall's inequality then yields
\begin{equation}\label{eq:vzeta-strong-bound}
 \norm{v_n}{L^\infty(0,t;\dot B^{s-2}_{p,1})}
 +\norm{v_n}{L^1(0,t;\dot B^s_{p,1})}
 +\norm{\zeta_n}{L^\infty(0,t;\dot B^{s-1}_{p,1})}
 \lesssim t^2 2^{-n}.
\end{equation}
The expansion \eqref{eq:besov-first-order-expansion} follows from the definition of $\zeta_n$.
\end{proof}

We use \eqref{eq:besov-first-order-expansion} to prove fixed-time
separation for $1\le p<2d$.  The embedding
$\dot B^s_{p,1}\hookrightarrow\dot B^s_{p,\infty}$ gives
\begin{align}\label{eq:low-separation-start}
&\norm{u^{1,n}(t)-u^{-1,n}(t)}{\dot B^{s-1}_{p,1}}+
\norm{\tau^{1,n}(t)-\tau^{-1,n}(t)}{\dot B^s_{p,1}}
\notag\\
&\qquad\ge
\norm{\tau^{1,n}(t)-\tau^{-1,n}(t)}{\dot B^s_{p,\infty}}.
\end{align}
The low-frequency term $\mu_2D(g_n)$ has no contribution to
$\dot\Delta_n$ for all large $n$, while
\[
 \norm{Q_b(g_n,\tau_n)}{\dot B^s_{p,\infty}}
 +\norm{D(g_n)}{\dot B^s_{p,\infty}}
 \lesssim2^{-n}.
\]
Hence \Cref{lem:besov-key-lower} implies
\begin{equation}\label{eq:low-Pn-lower}
 \liminf_{n\to\infty}2^{ns}
 \norm{\dot\Delta_nP_n}{L^p}\ge c_*>0.
\end{equation}
Moreover,
\[
 2^{ns}\norm{\dot\Delta_n
 (\tau^{-1,n}(t)-e^{-\alpha t}\tau_n-tP_n)}{L^p}
 \le 2^n
 \norm{\tau^{-1,n}(t)-e^{-\alpha t}\tau_n-tP_n}
 {\dot B^{s-1}_{p,\infty}}.
\]
Using \eqref{eq:besov-first-order-expansion}, we obtain
\[
 \norm{\tau^{1,n}(t)-\tau^{-1,n}(t)}{\dot B^s_{p,\infty}}
 \ge t\,2^{ns}\norm{\dot\Delta_nP_n}{L^p}
      -Ct^2.
\]
Taking the lower limit and using \eqref{eq:low-Pn-lower} gives
\begin{equation}\label{eq:low-fixed-time-final}
 \liminf_{n\to\infty}
 \norm{(u^{1,n},\tau^{1,n})(t)-(u^{-1,n},\tau^{-1,n})(t)}{X_p}
 \ge c_*t-Ct^2.
\end{equation}
This completes the proof of \Cref{thm:main}\textnormal{(i)}.

\section{The high-integrability range}\label{sec:high-p-proof}

In this section $2d\le p<\infty$ and
\[
 0<s=\frac dp\le\frac12.
\]
We use the stress packet \eqref{eq:fn-definition}--\eqref{eq:taun-definition}
and the low-frequency field $g_n$ from \eqref{eq:gn-definition}.
Choose the explicit exponent
\begin{equation}\label{eq:theta-window}
 \theta=\frac{2-s}{3-s}.
\end{equation}
For $0<s\le1/2$, this choice satisfies
\[
 \frac12<\theta<1,
 \qquad
 \frac{2(1-s)}{3-s}<\theta<\frac{2(1-s)}{2-s}.
\]
In particular, $\theta=3/5$ at $p=2d$.  Put
\begin{equation}\label{eq:high-times-amplitudes}
 t_n=2^{-\theta n},\qquad
 \delta_n=2^{-n/(3-s)}.
\end{equation}
Then $t_n\downarrow0$, $\delta_n\downarrow0$, and
\begin{equation}\label{eq:one-wavelength}
 t_n\delta_n=2^{-n}.
\end{equation}
Let $(u^{-1,n},\tau^{-1,n})$ denote the solution of \eqref{eq:general-model} with
initial data
\begin{equation}\label{eq:high-perturbed-data}
 (u^{-1,n},\tau^{-1,n})|_{t=0}=(2^{\theta n}g_n,\tau_n).
\end{equation}
The comparison solution is
\begin{equation}\label{eq:high-base-solution}
 (u^{1,n},\tau^{1,n})(t)=(0,e^{-\alpha t}\tau_n).
\end{equation}

\begin{lemma}\label{lem:high-critical-bounds}
There exist $T_0>0$ and $C>0$, independent of $n$, such that the solutions
\eqref{eq:high-perturbed-data} exist on $[0,T_0]$ and, for
$0<t\le\min\{T_0,t_n\}$,
\begin{align}
&\norm{u^{-1,n}}{L^\infty(0,t;\dot B^{s-1}_{p,1})}
 +\norm{u^{-1,n}}{L^1(0,t;\dot B^{s+1}_{p,1})}
 \le C(\delta_n+t),\label{eq:high-critical-u}\\
&\norm{\tau^{-1,n}}{L^\infty(0,t;\dot B^s_{p,1})}\le C.
\label{eq:high-critical-stress}
\end{align}
Consequently,
\begin{equation}\label{eq:high-lipschitz-small}
 \int_0^{t_n}\norm{\nabla u^{-1,n}(t)}{L^\infty}\,\dd t
 \le C(\delta_n+t_n)=o(1).
\end{equation}
\end{lemma}

\begin{proof}
By \eqref{eq:gn-size},
$\|u^{-1,n}(0)\|_{\dot B^{s-1}_{p,1}}=
2^{\theta n}\|g_n\|_{\dot B^{s-1}_{p,1}}\lesssim\delta_n\to0$.
Thus \Cref{prop:uniform-lifespan} gives a common $T_0$ and
\eqref{eq:high-critical-u}--\eqref{eq:high-critical-stress}.
After increasing $n_0$, we have $t_n\le T_0$.  Finally,
\[
 \|\nabla u^{-1,n}\|_{L^\infty}
 \lesssim\|u^{-1,n}\|_{\dot B^{s+1}_{p,1}}
\]
gives \eqref{eq:high-lipschitz-small}.
\end{proof}

\begin{lemma}\label{lem:high-Lp-bounds}
For all sufficiently large $n$,
\begin{align}
 \sup_{0\le t\le t_n}\norm{\tau^{-1,n}(t)}{L^p}
 &\le C2^{-ns},\label{eq:high-stress-Lp}\\
 \sup_{0\le t\le t_n}
 \bigl(\norm{u^{-1,n}(t)}{L^p}+\norm{u^{-1,n}(t)}{L^\infty}\bigr)
 &\le C\delta_n.\label{eq:high-velocity-Lp-Linf}
\end{align}
\end{lemma}

\begin{proof}
By interpolation between
$\dot B^{s-1}_{p,1}$ and $\dot B^{s+1}_{p,1}$,
\[
 \norm{\nabla u^{-1,n}}{L^p}
 \lesssim\norm{u^{-1,n}}{\dot B^1_{p,1}}
 \lesssim
 \norm{u^{-1,n}}{\dot B^{s-1}_{p,1}}^{s/2}
 \norm{u^{-1,n}}{\dot B^{s+1}_{p,1}}^{1-s/2}.
\]
H\"older's inequality in time and \Cref{lem:high-critical-bounds} imply
\begin{align}
 \int_0^{t_n}\norm{\nabla u^{-1,n}(t)}{L^p}\,\dd t
 &\lesssim (\delta_n+t_n)t_n^{s/2}
 \lesssim \delta_nt_n^{s/2}\notag\\
 &=2^{-n(s+\eta_s)}=o(2^{-ns}),
 \label{eq:grad-u-Lp-small}
\end{align}
where $t_n=o(\delta_n)$ and
\[
 \eta_s=\frac{2-4s+s^2}{2(3-s)}>0
 \qquad (0<s\le1/2).
\]  The $L^p$ estimate for the stress equation gives
\[
 \norm{\tau^{-1,n}(t)}{L^p}
 \le \exp\!\left(C\int_0^t\norm{\nabla u^{-1,n}}{L^\infty}\,\dd r\right)
 \left(\norm{\tau_n}{L^p}
 +C\int_0^t\norm{\nabla u^{-1,n}}{L^p}\,\dd r\right).
\]
Since $\norm{\tau_n}{L^p}\lesssim2^{-ns}$, the relations
\eqref{eq:high-lipschitz-small} and \eqref{eq:grad-u-Lp-small} prove
\eqref{eq:high-stress-Lp}.

For $q\in\{p,\infty\}$, the heat kernel and the Leray projector satisfy
\begin{equation}\label{eq:heat-Lp-Lq}
 \norm{e^{\nu r\Delta}\PP\Div F}{L^q}
 \le C r^{-a_q}\norm{F}{L^p},
 \qquad
 a_p=\frac12,\quad a_\infty=\frac{1+s}{2}.
\end{equation}
Define, for $0\le t\le t_n$,
\[
 M_n(t)=\sup_{0\le r\le t}
 \bigl(\|u^{-1,n}(r)\|_{L^p}+\|u^{-1,n}(r)\|_{L^\infty}\bigr).
\]
Duhamel's formula and \eqref{eq:high-stress-Lp} imply
\[
 M_n(t)\le A\delta_n
 +Bt^{(1-s)/2}\bigl(M_n(t)^2+2^{-ns}\bigr),
\]
for fixed constants $A,B>0$, with $A$ enlarged to dominate the initial
norms.  The chosen exponent gives
\[
 \frac{2^{-ns}t_n^{(1-s)/2}}{\delta_n}
 =2^{-ns/2}\longrightarrow0,
 \qquad
 \delta_nt_n^{(1-s)/2}\longrightarrow0.
\]
On an interval where $M_n(t)\le2A\delta_n$, these two limits improve the
last inequality to $M_n(t)\le(3A/2)\delta_n$ for all sufficiently large
$n$.  Continuity excludes a first crossing of $2A\delta_n$ and proves
\eqref{eq:high-velocity-Lp-Linf}.
\end{proof}

We next use these bounds to expand the flow and its inverse on the
wavelength scale $2^{-n}$.  Let $X_n$ be the volume-preserving flow
generated by $u^{-1,n}$,
\[
 \partial_tX_n(t,y)=u^{-1,n}(t,X_n(t,y)),\qquad X_n(0,y)=y,
\]
and let $A_n(t)=X_n(t)^{-1}$.

\begin{lemma}\label{lem:high-flow-expansion}
At time $t_n$,
\begin{align}
 \norm{X_n(t_n)-\Id-g_n}{L^\infty}&=o(2^{-n}),
 \label{eq:high-flow-expansion}\\
 \norm{A_n(t_n)-\Id+g_n}{L^\infty}&=o(2^{-n}).
 \label{eq:high-inverse-expansion}
\end{align}
Moreover,
\begin{equation}\label{eq:high-flow-bilip}
 \norm{\nabla X_n(t_n)-I}{L^\infty}
 +\norm{\nabla A_n(t_n)-I}{L^\infty}=o(1).
\end{equation}
\end{lemma}

\begin{proof}
Write $w_n(t)=u^{-1,n}(t)-2^{\theta n}e^{\nu t\Delta}g_n$.  By
\eqref{eq:heat-Lp-Lq}, \Cref{lem:high-Lp-bounds}, and Duhamel's formula,
\begin{equation}\label{eq:high-w-Linf}
 \norm{w_n(t)}{L^\infty}
 \le Ct^{(1-s)/2}\bigl(\delta_n^2+2^{-ns}\bigr),
 \qquad 0\le t\le t_n.
\end{equation}
Also \eqref{eq:high-velocity-Lp-Linf} gives
$\norm{X_n(t)-\Id}{L^\infty}\le C\delta_nt$.  Since $t_n2^{\theta n}=1$,
\begin{align*}
&\norm{X_n(t_n)-\Id-g_n}{L^\infty}\\
&\quad\le
 \int_0^{t_n}\norm{w_n(t)}{L^\infty}\,\dd t
 +2^{\theta n}\int_0^{t_n}
   \norm{(e^{\nu t\Delta}-I)g_n}{L^\infty}\,\dd t\\
&\qquad
 +2^{\theta n}\int_0^{t_n}\norm{\nabla e^{\nu t\Delta}g_n}{L^\infty}
       \norm{X_n(t)-\Id}{L^\infty}\,\dd t\\
&\quad\le C\Bigl[
 t_n^{(3-s)/2}\bigl(\delta_n^2+2^{-ns}\bigr)
 +\delta_nt_n^2+\delta_n^2t_n^2\Bigr].
\end{align*}
Each term is $o(2^{-n})$.  Indeed, by \eqref{eq:one-wavelength},
\[
\begin{aligned}
 t_n^{(3-s)/2}\delta_n^2
 &=2^{-n}\delta_nt_n^{(1-s)/2}=o(2^{-n}),\\
 t_n^{(3-s)/2}2^{-ns}
 &=2^{-n(1+s/2)}=o(2^{-n}),\\
 \delta_nt_n^2&=2^{-n}t_n=o(2^{-n}),\\
 \delta_n^2t_n^2&=2^{-2n}=o(2^{-n}).
\end{aligned}
\]
This proves \eqref{eq:high-flow-expansion}.

Relation \eqref{eq:high-lipschitz-small} and the standard differential
inequalities for the flow and inverse flow give \eqref{eq:high-flow-bilip}.
Write
\[
 r_n(y):=X_n(t_n,y)-y-g_n(y).
\]
Then $\norm{r_n}{L^\infty}=o(2^{-n})$ by
\eqref{eq:high-flow-expansion}, and direct substitution gives
\[
\begin{aligned}
&y-X_n(t_n,y)+g_n\bigl(X_n(t_n,y)\bigr)\\
&\qquad=g_n\bigl(X_n(t_n,y)\bigr)-g_n(y)-r_n(y).
\end{aligned}
\]
Since the preceding flow bound and \eqref{eq:one-wavelength} give
$\norm{X_n(t_n)-\Id}{L^\infty}\lesssim2^{-n}$, while
$\norm{\nabla g_n}{L^\infty}\lesssim2^{-n}$ by \eqref{eq:gn-definition},
\[
 \norm{g_n\bigl(X_n(t_n,\cdot)\bigr)-g_n}{L^\infty}
 \lesssim
 \norm{\nabla g_n}{L^\infty}
 \norm{X_n(t_n)-\Id}{L^\infty}
 =o(2^{-n}).
\]
Thus the left-hand side of the preceding identity is $o(2^{-n})$.
Because $A_n(t_n)\bigl(X_n(t_n,y)\bigr)=y$ and
$X_n(t_n,\cdot)$ is a diffeomorphism, taking the supremum over $y$
gives \eqref{eq:high-inverse-expansion}.
\end{proof}

To quantify the phase shift produced by the leading term in the
inverse-flow expansion, define
\begin{equation}\label{eq:Psi-definition}
 \Psi_n(x)=x-g_n(x).
\end{equation}
For all large $n$, $\Psi_n$ is a bi-Lipschitz diffeomorphism.

\begin{lemma}\label{lem:phase-shift}
There exists $c_0>0$ such that
\begin{equation}\label{eq:phase-shift-lower}
 \liminf_{n\to\infty}2^{ns}
 \norm{\dot\Delta_n(\tau_n\circ\Psi_n-\tau_n)}{L^p}
 \ge c_0.
\end{equation}
\end{lemma}

\begin{proof}
Put $\kappa=17/12$ and set
\[
 \begin{aligned}
 a(x)&=\phi(x_1)\phi(x_2)\Phi(x_3,\ldots,x_d),\\
 \psi(x)&=\kappa 2^n(g_n)_1(x)
 =-\Phi(x_3,\ldots,x_d)\phi(x_1)\phi'(x_2).
 \end{aligned}
\]
The principal component of the packet is
\begin{equation}\label{eq:tau22-principal-high}
 (\tau_n)_{22}
 =-\kappa^2 2^{-ns}a(x)\cos(\kappa2^nx_1)+r_n,
 \qquad
 2^{ns}\norm{r_n}{L^p}\longrightarrow0.
\end{equation}
Since $\Psi_n-\Id=O(2^{-n})$ in $W^{1,\infty}$, every fixed
$A\in\cS$ satisfies
\[
 \norm{A\circ\Psi_n-A}{L^p}\lesssim
 \norm{\Psi_n-\Id}{L^\infty}\norm{\nabla A}{L^p}=O(2^{-n}).
\]
In particular, the $L^p$-boundedness of $\dot\Delta_n$ gives
\[
\begin{aligned}
2^{ns}\norm{\dot\Delta_n(a\circ\Psi_n-a)}{L^p}
&\lesssim 2^{ns}\norm{a\circ\Psi_n-a}{L^p}\\
&\lesssim 2^{ns}\norm{\Psi_n-\Id}{L^\infty}
  \norm{\nabla a}{L^p}\\
&=O\bigl(2^{-n(1-s)}\bigr)=o(1).
\end{aligned}
\]
For the remainder terms, the uniform bi-Lipschitz bounds for $\Psi_n$ imply
\[
\begin{aligned}
2^{ns}\norm{\dot\Delta_n(r_n\circ\Psi_n-r_n)}{L^p}
&\lesssim 2^{ns}\bigl(\norm{r_n\circ\Psi_n}{L^p}
 +\norm{r_n}{L^p}\bigr)\\
&\lesssim 2^{ns}\norm{r_n}{L^p}\longrightarrow0.
\end{aligned}
\]
Thus, up to an $o(1)$ error and the harmless nonzero factor $-\kappa^2$,
the leading difference in
\eqref{eq:tau22-principal-high} is therefore
\begin{align*}
&a(x)\bigl[
 \cos(\kappa2^nx_1-\psi(x))-\cos(\kappa2^nx_1)
 \bigr]\\
&\qquad=2a(x)\sin\!\left(\frac{\psi(x)}2\right)
 \sin\!\left(\kappa2^nx_1-\frac{\psi(x)}2\right).
\end{align*}
For every $A\in\cS(\R^d)$, modulation of the multiplier defining
$\dot\Delta_n$ gives
\begin{equation}\label{eq:semiclassical-block}
 \norm{e^{-i\kappa2^nx_1}\dot\Delta_n
 (Ae^{i\kappa2^nx_1})-\varphi(\kappa e_1)A}{L^p}
 \longrightarrow0.
\end{equation}
Indeed, after conjugation the multiplier is
$\varphi(2^{-n}D+\kappa e_1)$, which converges on Schwartz functions to the
constant multiplier $\varphi(\kappa e_1)$.  The analogous statement holds
for the negative carrier.  Set
\[
 B(x)=2a(x)\sin\!\left(\frac{\psi(x)}2\right).
\]
The variable slow phase then satisfies the averaging identity
\[
 \int_{\R^d}|B(x)|^p
 \left|\sin\bigl(\kappa2^nx_1-\psi(x)/2\bigr)\right|^p\,\dd x
 \longrightarrow m_p\|B\|_{L^p}^p>0.
\]
Applying
\eqref{eq:semiclassical-block} to the two complex amplitudes in the sine
and using this averaging identity, we obtain
\[
 \liminf_{n\to\infty}
 \norm{\dot\Delta_n
 \bigl(B(x)\sin(\kappa2^nx_1-\psi(x)/2)\bigr)}{L^p}>0.
\]
Together with \eqref{eq:tau22-principal-high}, this proves
\eqref{eq:phase-shift-lower}.
\end{proof}

We now transfer this lower bound to the stress component of the solution.
Along the flow, the stress equation has the exact representation
\begin{align}\label{eq:high-lagrangian-formula}
 \tau^{-1,n}(t,x)
 &=e^{-\alpha t}\tau_n(A_n(t,x))\\
 &\quad+\int_0^t e^{-\alpha(t-r)}
 \bigl(\mu_2D(u^{-1,n})-Q_b(u^{-1,n},\tau^{-1,n})\bigr)
 \bigl(r,X_n(r,A_n(t,x))\bigr)\,\dd r.
 \notag
\end{align}
For $0<s<1$, composition by a volume-preserving bi-Lipschitz map whose
Lipschitz constants are uniformly bounded is continuous on
$\dot B^s_{p,1}$; see \cite{BahouriCheminDanchin}.  Hence
\begin{align}
&\norm{\tau^{-1,n}(t_n)-e^{-\alpha t_n}\tau_n\circ A_n(t_n)}
 {\dot B^s_{p,1}}\notag\\
&\quad\lesssim
 \int_0^{t_n}
 \bigl(1+\norm{\tau^{-1,n}(r)}{\dot B^s_{p,1}}\bigr)
 \norm{u^{-1,n}(r)}{\dot B^{s+1}_{p,1}}\,\dd r
 \lesssim\delta_n+t_n=o(1).
 \label{eq:high-source-small}
\end{align}

\Cref{lem:high-flow-expansion} gives
$\norm{A_n(t_n)-\Psi_n}{L^\infty}=o(2^{-n})$.  We use the elementary
close-composition estimate
\[
 \norm{f\circ\Phi-f\circ\Psi}{L^p}
 \le C\norm{\Phi-\Psi}{L^\infty}\norm{\nabla f}{L^p}
\]
for maps $\Phi,\Psi$ uniformly close to $\Id$ in $W^{1,\infty}$.  Therefore,
\begin{equation}\label{eq:high-close-composition}
 2^{ns}\norm{\dot\Delta_n
 (\tau_n\circ A_n(t_n)-\tau_n\circ\Psi_n)}{L^p}
 \lesssim 2^n\norm{A_n(t_n)-\Psi_n}{L^\infty}=o(1),
\end{equation}
where we used
$\norm{\nabla\tau_n}{L^p}\lesssim2^{n(1-s)}$.

Combining \eqref{eq:high-base-solution},
\eqref{eq:high-source-small}, \eqref{eq:high-close-composition}, and
\Cref{lem:phase-shift}, and observing that $e^{-\alpha t_n}\to1$, we obtain
\begin{align}
&\liminf_{n\to\infty}
 \norm{(u^{-1,n},\tau^{-1,n})(t_n)-(u^{1,n},\tau^{1,n})(t_n)}{X_p}\notag\\
&\qquad\ge
 \liminf_{n\to\infty}2^{ns}
 \norm{\dot\Delta_n
 (\tau^{-1,n}(t_n)-e^{-\alpha t_n}\tau_n)}{L^p}
 \ge c_0>0.
 \label{eq:high-final-separation}
\end{align}
On the other hand,
\[
 \norm{(2^{\theta n}g_n,\tau_n)-(0,\tau_n)}{X_p}
 =2^{\theta n}\norm{g_n}{\dot B^{s-1}_{p,1}}
 \lesssim\delta_n\longrightarrow0.
\]
This proves \Cref{thm:main}\textnormal{(ii)} and completes the proof of
\Cref{thm:main}.

\section{Conclusion}\label{sec:conclusion}

We have proved non-uniform dependence on initial data for the incompressible
nondiffusive Oldroyd--B system in the critical phase space $X_p$ for every
$d\ge2$ and $1\le p<\infty$.  For $1\le p<2d$, separation occurs at every
sufficiently small fixed positive time and follows from a high--low
frequency expansion of the transported stress.  For $2d\le p<\infty$,
separation is obtained along times $t_n\downarrow0$ through a finite
Lagrangian phase shift of a wavelength-scale stress packet.  The latter
argument avoids the lower-order Eulerian product estimate that is
unavailable at and above $p=2d$.

Thus, on the bounded family constructed here, continuous dependence in the
critical $\ell^1$-Besov topology cannot be strengthened to uniform
continuity: initial velocity--stress pairs can converge in $X_p$, whereas
the corresponding classical solutions remain separated in $X_p$ during a
common lifespan.  The two constructions also identify the product
threshold $p=2d$ as a change in proof mechanism, from an Eulerian
first-order expansion to a Lagrangian displacement argument.  The endpoint
$p=\infty$ and systems with positive stress diffusion lie outside the scope
of the present analysis.

\section*{Declaration of competing interest}
The authors declare that there are no known competing financial interests or
personal relationships that could have appeared to influence the work
reported in this paper.

\section*{Author contributions}
Maotuo Guo: Conceptualization, formal analysis, methodology,
writing---original draft, and writing---review and editing.
Ting Wang: Formal analysis, validation, and writing---review and editing.
Both authors have read and approved the final manuscript.

\section*{Funding}
This research was supported by the Natural Science Foundation of Heilongjiang
Province (Grant No. PL2025A010).

\section*{Data availability}
No data were generated or analyzed for the research described in this article.

\end{document}